\documentclass[oneside, a4paper, 11pt]{amsart}
\usepackage[utf8]{inputenc}
\usepackage[T1]{fontenc}

\usepackage{amsfonts, amsmath,amsthm,amssymb,bbm,comment,mathrsfs}

\usepackage[ttscale=.85]{libertine}
\usepackage{libertinust1math}
\DeclareSymbolFont{cmarrows}{OMS}{cmsy}{m}{n}
\DeclareMathSymbol{\mapstochar}{\mathrel}{cmarrows}{"37}

\usepackage[tracking=true]{microtype}
\SetTracking
  {encoding=T1, shape=sc}
  {10}
\SetProtrusion
  {encoding=T1,size={7,8}}
  {1={ ,750},2={ ,500},3={ ,500},4={ ,500},5={ ,500},
    6={ ,500},7={ ,600},8={ ,500},9={ ,500},0={ ,500}}

\newcommand*{\cat}[1]{\ensuremath{\mathcal{#1}}} 
\newcommand*{\functor}[1]{\ensuremath{\mathrm{#1}}} 

\renewcommand{\colon}{\!\nobreak\mskip2mu\mathpunct{}\nonscript%
\mkern-\thinmuskip{:}\mskip6muplus1mu\relax%
}
\newcommand{\from}{\colon}

\newcommand*{\nt}{\Longrightarrow}

\renewcommand*{\to}{\longrightarrow}
\renewcommand*{\mapsto}{\longmapsto}

\usepackage{scalerel}   
\makeatletter
\let\@tl\triangleleft
\let\@tr\triangleright
\newcommand*{\@smallTriangle}[2]{\vcenter{\hbox{\scalebox{0.75}{\ensuremath{#1#2}}}}}
\newcommand*{\@medTriangle}[2]{\vcenter{\hbox{\scalebox{0.90}{\ensuremath{#1#2}}}}}
\newcommand*{\lact}{\mathbin{\mathpalette\@smallTriangle\@tr}}
\newcommand*{\ract}{\mathbin{\mathpalette\@smallTriangle\@tl}}
\let\@btl\blacktriangleleft
\let\@btr\blacktriangleright
\newcommand*{\blact}{\mathbin{\mathpalette\@medTriangle\@btr}}
\newcommand*{\bract}{\mathbin{\mathpalette\@medTriangle\@btl}}
\renewcommand*{\triangleright}{\lact}
\renewcommand*{\triangleleft}{\ract}
\renewcommand*{\blacktriangleright}{\blact}
\renewcommand*{\blacktriangleleft}{\bract}

\DeclareRobustCommand{\SkipTocEntry}[5]{}

\numberwithin{equation}{section}

\numberwithin{figure}{section}

\usepackage{thmtools,mathtools}
\usepackage{graphicx,enumitem,stmaryrd}
\usepackage{multicol}
\usepackage{xparse}
\usepackage{leftidx}    

\usepackage{anyfontsize}
\allowdisplaybreaks[4]
\usepackage[table]{xcolor}
\usepackage[normalem]{ulem}
\usepackage{bm, tensor}
\usepackage{tikz,tikz-cd}
\usetikzlibrary{matrix}
\usetikzlibrary{fit}
\usetikzlibrary{calc}
\tikzcdset{
  arrow style=tikz,
  diagrams={>={Straight Barb}}
}

\definecolor{blue}{rgb}{0.38, 0.51, 0.71}
\definecolor{red}{RGB}{175, 49, 39}
\definecolor{green}{RGB}{146, 227, 95}
\usepackage[english]{babel}
\usepackage[colorlinks, linktoc=page, linkcolor={red}, citecolor={green!65!black}, urlcolor={blue}]{hyperref}
\addto\extrasenglish{%
}

\makeatletter
\def\slashedarrowfill@#1#2#3#4#5{%
$\m@th\thickmuskip0mu\medmuskip\thickmuskip\thinmuskip\thickmuskip
  \relax#5#1\mkern-7mu%
  \cleaders\hbox{$#5\mkern-2mu#2\mkern-2mu$}\hfill
  \mathclap{#3}\mathclap{#2}%
  \cleaders\hbox{$#5\mkern-2mu#2\mkern-2mu$}\hfill
  \mkern-7mu#4$%
}
\def\rightslashedarrowfill@{%
\slashedarrowfill@\relbar\relbar\mapstochar\rightarrow}
\newcommand\xslashedrightarrow[2][]{%
\ext@arrow 0055{\rightslashedarrowfill@}{#1}{#2}}
\makeatother

\makeatletter
\newcommand{\ostar}{\mathbin{\mathpalette\make@circled\star}}
\newcommand{\make@circled}[2]{%
\ooalign{$\m@th#1\smallbigcirc{#1}$\cr\hidewidth$\m@th#1#2$\hidewidth\cr}%
}
\newcommand{\smallbigcirc}[1]{%
\vcenter{\hbox{\scalebox{0.77778}{$\m@th#1\bigcirc$}}}%
}
\makeatother

\usepackage{adjustbox}

\usepackage{CJKutf8}

\usetikzlibrary{backgrounds}
\usetikzlibrary{arrows}
\usetikzlibrary{shapes,shapes.geometric,shapes.misc}
\tikzstyle{tikzfig}=[baseline=-0.25em,scale=0.5]
\pgfkeys{/tikz/tikzit fill/.initial=0}
\pgfkeys{/tikz/tikzit draw/.initial=0}
\pgfkeys{/tikz/tikzit shape/.initial=0}
\pgfkeys{/tikz/tikzit category/.initial=0}
\pgfdeclarelayer{edgelayer}
\pgfdeclarelayer{nodelayer}
\pgfsetlayers{background,edgelayer,nodelayer,main}
\tikzstyle{none}=[inner sep=0mm]
\tikzstyle{every loop}=[]
\tikzstyle{whitedot}=[fill=white, draw, shape=circle, scale=0.3, tikzit draw=black, tikzit shape=circle, tikzit fill=white]
\tikzstyle{blackdot}=[fill=black, draw, shape=circle, scale=0.3, tikzit draw=black, tikzit shape=circle, tikzit fill=black]
\tikzstyle{box}=[fill=white, draw=black, shape=rectangle, tikzit fill=white]
\tikzstyle{BL}=[draw=black, shape=circle, fill=black, scale=0.3]
\tikzstyle{PP}=[draw={rgb,255:red,102;green,41;blue,163}, shape=circle, fill={rgb,255:red,102;green,41;blue,163}, scale=0.3]
\tikzstyle{morphism-edge}=[-, draw=black, thick]
\tikzstyle{cotensor}=[-, draw=gray]
\tikzstyle{braid-over}=[-, draw=white, thick, double=black, double distance=0.8pt, tikzit draw={rgb,255: red,128; green,0; blue,128}]
\tikzstyle{purple-over}=[-, draw=white, thick, double={rgb,255:red,102;green,41;blue,163}, double distance=0.8pt, tikzit draw={rgb,255:red,102;green,41;blue,163}]
\tikzstyle{purple}=[-, draw={rgb,255:red,102;green,41;blue,163}, thick]
\tikzstyle{blue-under}=[-, draw={rgb,255:red,0;green,128;blue,128}, thick]
\tikzstyle{ddd}=[-, draw=black, dash dot dot]
\tikzstyle{unit}=[-, draw=black, densely dotted]
\tikzstyle{Front}=[-, draw=black, fill={rgb,255; red,255; green,255; blue,255}, opacity=0.8]
\tikzstyle{Hidden}=[-, draw=black, fill={rgb,255; red,255; green,255; blue,255}, opacity=0.2]
\tikzstyle{directed}=[-, thick, black, decoration={markings, mark=at position 0.5 with {\arrow{>}}}, postaction=decorate]
\newcommand{\tikzfig}[1]{{%
    \tikzstyle{every picture}=[tikzfig]
    \IfFileExists{#1.tikz}
    {\input{#1.tikz}}
    {%
      \IfFileExists{figures/#1.tikz}
      {\input{figures/#1.tikz}}
      {\tikz[baseline=-0.5em]{\node[draw=red,font=\color{red},fill=red!10!white] {\textit{#1}};}}%
    }%
}}

\tikzcdset{scale cd/.style={every label/.append style={scale=#1},
  cells={nodes={scale=#1}}}}

\calclayout

\usetikzlibrary{calc}
\usetikzlibrary{decorations.pathmorphing}
\tikzset{curve/.style={settings={#1},to path={(\tikztostart)
  .. controls ($(\tikztostart)!\pv{pos}!(\tikztotarget)!\pv{height}!270:(\tikztotarget)$)
  and ($(\tikztostart)!1-\pv{pos}!(\tikztotarget)!\pv{height}!270:(\tikztotarget)$)
  .. (\tikztotarget)\tikztonodes}},
  settings/.code={\tikzset{quiver/.cd,#1}
      \def\pv##1{\pgfkeysvalueof{/tikz/quiver/##1}}},
  quiver/.cd,pos/.initial=0.35,height/.initial=0}

\tikzset{tail reversed/.code={\pgfsetarrowsstart{tikzcd to}}}
\tikzset{2tail/.code={\pgfsetarrowsstart{Implies[reversed]}}}
\tikzset{2tail reversed/.code={\pgfsetarrowsstart{Implies}}}
\tikzset{no body/.style={/tikz/dash pattern=on 0 off 1mm}}

\ProvideDocumentCommand{\hypersetup}{m}{}

\newtheorem{theoremm}{Theorem}[section]

\declaretheorem[style=plain,name=Theorem,numberlike=theoremm]{theorem}
\declaretheorem[style=plain,name=Theorem,numbered=no]{theorem*}

\declaretheorem[style=plain,name=Lemma,numberlike=theoremm]{lemma}
\declaretheorem[style=plain,name=Proposition,numberlike=theoremm]{proposition}
\declaretheorem[style=plain,name=Corollary,numberlike=theoremm]{corollary}

\declaretheorem[style=definition,name=Definition,numberlike=theorem]{definition}

\declaretheorem[style=remark,name=Remark,numberlike=theorem]{remark}

\usepackage[cal=boondoxo, calscaled=0.96, bb=dsserif]{mathalfa}

\newcommand{\on}[1]{\operatorname{#1}}
\newcommand{\kotimes}{\otimes_{\Bbbk}}
\newcommand{\setj}[1]{\left\{ #1 \right\}}

\newcommand{\dotu}{\dot{\mathcal{U}}_{q}(\mathfrak{g})}
\newcommand{\justu}{\mathcal{U}_{q}(\mathfrak{g})}
\newcommand{\wmod}{\justu\text{\rm -}\!\on{WeightMod}}
\newcommand*{\blank}{{-}}

\newcommand*{\xiso}{%
\overset{\smash{\raisebox{-0.65ex}{\ensuremath{\scriptstyle\sim}}}%
                \,}%
        {\to}%
}
\newcommand*{\xIso}{%
\overset{\smash{\raisebox{-0.65ex}{\ensuremath{\scriptstyle\sim}}}%
                \,}%
        {\nt}%
}

\DeclareFontFamily{U}{DSSerif}{\skewchar \font =45}
\DeclareFontShape{U}{DSSerif}{m}{n}{<-> s*[1]  DSSerif}{}
\DeclareFontSubstitution{U}{DSSerif}{m}{n}
\DeclareMathAlphabet{\mathbbbb}{U}{DSSerif}{m}{n}

\DeclareMathAlphabet\EuRoman{U}{eur}{m}{n}
\SetMathAlphabet\EuRoman{bold}{U}{eur}{b}{n}

\usepackage[a4paper, margin=1in]{geometry}
\usepackage{lscape,mathdots}
\usepackage{enumitem}
\setenumerate[1]{label=(\roman*)} 

\title[]{Reconstruction of Lusztig's idempotented form of $\mathrm{U}_{q}(\mathfrak{g})$ as a Hopf monad \\
 \small or: connecting the dot}
\author{Mateusz Stroi{\' n}ski}

\begin{document}
\begin{abstract}
 We show that the modified form $\dotu$ of the quantum enveloping algebra $\justu$, equipped with its partial comultiplication operations, is naturally realized as a Hopf monad on the category of spaces graded by the weight lattice. This gives a precise categorical interpretation of the ``generalized bialgebra'' structure of $\dotu$. The category of modules for this monad is the category of weight modules over $\justu$, and so $\dotu$ is obtained from this category by the Hopf-monadic variant of Tannakian reconstruction.
\end{abstract}

\maketitle

\section{Introduction}\label{sec:introduction}

Let $\mathfrak{g}$ be a Kac--Moody algebra and let $\justu$ be the associated quantum enveloping algebra.
In \cite{Lu}, Lusztig described the {\it modified form} $\dotu$ of $\justu$, an associative $\mathbb{Q}(v)$-algebra which is not unital, but instead admits an infinite family of orthogonal idempotents jointly ``playing the role of the unit''---in other words, $\dotu$ is a {\it locally unital algebra}.
Moreover, $\dotu$ is equipped with additional structure maps resembling those defining the structure of a Hopf algebra.
A great account of the importance of $\dotu$, rather than merely $\justu$, for the idea of categorification of quantum groups, is given in \cite{KL}. Some of the properties of $\dotu$ crucial in that context are outlined in the introduction to {\it loc.cit.} In essence,
this document focuses on the interplay of the two first properties outlined in \cite{KL}, which we now cite verbatim:

\begin{enumerate}
 \item\label{property1} A $\dotu$-module is the same as a $\justu$-module which has an integral weight decomposition. These modules are of prime importance in the representation theory of $\justu$.
 \item\label{property2} $\dotu$ has analogues of the comultiplication, the antipode, and other symmetries of $\justu$.
\end{enumerate}

The guiding idea of this note is to reconstruct the comultiplication maps of Property~\ref{property2} from Property~\ref{property1}. Carrying out this idea, however, requires some technical care.

First, the tensor product of two weight modules is again a weight module---but while the weight spaces for the structural $\justu$-modules we consider are finite-dimensional, this property of weight modules is not preserved under the tensor product.\footnote{A potential alternative direction we do not pursue here is to investigate whether monoidal categories of modules with finite-dimensional weight spaces can be obtained by imposing restrictive conditions on the support of the modules.}
Hence, we consider the category of {\it all} weight modules. Since the weight space decomposition of the tensor product of two weight modules is prescribed by simultaneous eigenvalues of tensor products of operators, it is governed by the tensor product of $\mathbf{Vec}^{\Lambda}$, the category of spaces graded by the weight lattice of $\mathfrak{g}$.
Thus, the forgetful functor
$\wmod \rightarrow \mathbf{Vec}^{\Lambda}$ which remembers only the weight space decompositions, is monoidal, and hence can serve as the fiber functor for Tannakian reconstruction.

Since $\mathbf{Vec}^{\Lambda}$ is a symmetric monoidal category, it makes sense to consider Hopf algebra objects internal to $\mathbf{Vec}^{\Lambda}$. One is briefly tempted to think that the Tannakian formalism produces precisely such an object reconstructing $\wmod$, but such an object would merely constitute a $\Lambda$-graded Hopf algebra, which $\dotu$ certainly is not. Instead, the correct reconstruction formalism is that developed in \cite{Mo}, \cite{McC}, \cite{BV}, yielding a Hopf {\it monad} on $\mathbf{Vec}^{\Lambda}$, rather than a Hopf algebra.

We digress here to remark that \autoref{monadsection} gives a brief, self-contained introduction to monads which is intended to be particularly accessible to a representation theorist. For now, let us recall merely that a monad $\functor{T}$ on a category $\cat{A}$ comprises in particular its underlying endofunctor (by abuse of notation also denoted by) $\functor{T}\from \cat{A} \to \cat{A}$.


The crucial observation is in fact very simple: the monad $\functor{T}$ associated to $\dotu$ is obtained by setting
\begin{equation}\label{themathpart}
 \functor{T}(\Bbbk_{\lambda})_{\mu} = {}_{\mu}\dotu_{\lambda}, \text{ for } \lambda,\mu \in \Lambda.
\end{equation}
Here, $\Bbbk_{\lambda}$ denotes the one-dimensional $\Lambda$-graded space concentrated in degree $\lambda$, and $\functor{T}(\Bbbk_{\lambda})_{\mu}$ denotes the homogeneous component of degree $\mu$ of the $\Lambda$-graded space $\functor{T}(\Bbbk_{\lambda})$.

In fact, \autoref{themathpart} can be mimicked for any locally unital algebra $A$ with a prescribed set of local units $\setj{e_{i} \; | \; i \in I}$. Setting $T(\Bbbk_{i})_{j} = e_{j}Ae_{i}$ yields a monad on $\mathbf{Vec}^{I}$.

Indeed, these assignments are sufficient to define a functor on $\mathbf{Vec}^{I}$, since we may extend them uniquely to {\it coproducts} (i.e. possibly infinite direct sums) of one-dimensional graded spaces in such a way that the resulting functor $\functor{T}$ preserves coproducts, and any object of $\mathbf{Vec}^{I}$ is such a coproduct.

The main result of this note, culminating in \autoref{mainresult}, comes in two parts:
\begin{enumerate}
 \item\label{claim1} For a set $I$, we identify the data and axioms for a coproduct-preserving monad on $\mathbf{Vec}^{I}$ as precisely those for an algebra with local units labelled by $I$, or equally those for a category whose set of objects is $I$.
 \item\label{claim2} For a group $G$ and an algebra $A$ with local units labelled by $G$, we describe the additional structure on $A$ which corresponds to a Hopf monad structure on the associated monad on $\mathbf{Vec}^{G}$. Equivalently, we identify the structure on $A$ which corresponds to a tensor product on the category of (locally unital) $A$-modules which satisfies
 \[
  (M \otimes N)e_{g} = \bigoplus_{g=g'\cdot g''} Me_{g'}\otimes_{\Bbbk} Ne_{g''},
 \]
 thus rendering the forgetful functor $\on{Mod}(A) \rightarrow \mathbf{Vec}^{G}$ strict monoidal.
\end{enumerate}

Perhaps unsurprisingly, the data for $(A,\setj{e_{g} \; | \; g \in G})$ above consists of {\it comultiplication maps} $\Delta_{g,g',h,h'}\from e_{h\cdot h'}Ae_{g\cdot g'} \to e_{h}Ae_{g}\kotimes e_{h'}Ae_{g'}$ and a counit $\epsilon\from e_{1}Ae_{1} \to \Bbbk$, and the required axioms can be summarized as counitality, coassociativity, a rather complicated form of the bialgebra axiom describing compatiblity between the comultiplications and multiplication (\autoref{bialgebraaxiom}), and finally the more tame condition $\Delta_{g,h,g,h}(e_{g\cdot h}) = e_{g}\otimes e_{h}$.

What is more interesting is the additional finiteness condition inherent to this characterization: we require that for fixed $g,h,u \in G$ and a fixed vector $a \in e_{g\cdot h}Ae_{u}$, there is at most finitely many $u',u''$ such that $u = u'\cdot u''$ and $\Delta_{g,h,u,u'}(a) \neq 0$.

The case of Lusztig's modified form $\dotu$ is given by setting $\Bbbk = \mathbb{Q}(v)$, $G = \Lambda$ and $A = \dotu$, the comultiplication maps are the maps indicated in Property~\ref{property2} above, and the counit evaluates nontrivial PBW-monomials to zero and $e_{0}$ to $1$. The finiteness condition is easily verified on PBW monomials. Though expected, it is not completely trivial that the comultiplication maps on $\dotu$ obtained via  \autoref{mainresult} are the same as those introduced in \cite[Chapter~23]{Lu}. We verify this in \autoref{samemaps}, by first giving a precise categorical meaning to the equations of \cite[23.1.5]{Lu} and \cite[23.1.1(b)]{Lu}, showing that they constitute a {\it morphism of Hopf monads}.

As a sidenote, observe that in \autoref{mainresult}, the group $G$ is not required to be abelian. However, while \autoref{mainresult} can be applied to realize other ``idempotented'' constructions considered in the literature, such as \cite{EQ}, \cite{BHLW},\cite{SV}, the author is not aware of representation-theoretic examples involving a non-abelian group. Another natural question we leave open is a categorical account of other structures on $\dotu$, such as its antipode, the bar involution, or the $R$-matrix---we briefly comment on the last at the end of this document.

The paper is structured as follows. \autoref{sec:prelim} collects preliminaries on monads and Hopf monads, categories of graded vector spaces and functors between them. \autoref{sec:locallyunital} establishes the correspondence between locally unital algebras and monads described in Claim~\ref{claim1} above.
\autoref{sec:characterization} proves the main result, \autoref{mainresult}, characterizing Hopf monads on categories of graded spaces. Finally, \autoref{sec:reptheory} summarizes how to apply \autoref{mainresult} and Tannaka reconstruction to identify $\dotu$ and its comultiplications as a Hopf monad.

\addtocontents{toc}{\SkipTocEntry}
\subsection*{AI Disclosure}

AI was not used in any capacity (generating ideas, proof formalization or verification, proofreading, writing or otherwise) in the preparation of this manuscript.

\addtocontents{toc}{\SkipTocEntry}
\subsection*{Acknowledgements}\label{sec:acknowledgements}
M.S.\ gratefully acknowledges funding by the Knut and Alice Wallenberg Foundation (Grant No.\ 2024.0339).
M.S.\ additionally acknowledges support by the Deutsche Forschungsgemeinschaft (DFG, German Research Foundation) -- SFB 1624 -- `Higher structures, moduli spaces and integrability' – 506632645.
The author would like to thank the organizers of the
LMS Research School ``Algebraic Groups and Their Representations'' held at the University of Birmingham in July 2023, and especially thank Jon Brundan, whose excellent lectures during said research school led to the idea for this note. Additionally the author would like to thank Catharina Stroppel and Liao Wang for encouragement, as well as Tyler Franke, Zbigniew Wojciechowski and Tony Zorman for proofreading.

\section{Preliminaries}\label{sec:prelim}

Throughout, we fix a field $\Bbbk$. All the categories and functors are assumed to be $\Bbbk$-linear unless otherwise stated. The category of finite-dimensional vector spaces will be denoted by $\mathbf{vec}$ and the category of {\it small} vector spaces will be denoted by $\mathbf{Vec}$.

We will assume familiarity with the notions of a monoidal category and algebras (also known as algebra objects, or {\it monoids}) internal to them, and of module categories and modules (also known as module objects) in them. A good reference for these definitions is \cite{EGNO}.

\subsection{Monads}\label{monadsection}

\begin{definition}
 Given a category $\cat{A}$, a {\it monad $\functor{T}$ on $\cat{A}$} consists of an endofunctor of $\cat{A}$ equipped with a natural transformation $\mu\from \functor{T} \circ \functor{T} \Rightarrow \functor{T}$, to which we will refer as the {\it multiplication} of $\functor{T}$, and a natural transformation $\eta\from \on{Id}_{\cat{A}} \Rightarrow \functor{T}$, to which we will refer as the {\it unit} of $\functor{T}$. These data are required to satisfy the following axioms:
 \begin{enumerate}
  \item $\mu_{X} \circ\mu_{\functor{T}(X)}
  = \mu_{X} \circ \functor{T}(\mu_{X})$;
  \item $\mu_{X} \circ \functor{T}(\eta_{X}) = \on{id}_{\functor{T}(X)}$ and $\mu_{X} \circ \eta_{\functor{T}(X)} = \on{id}_{\functor{T}(X)}$.
 \end{enumerate}
These axioms express associativity of $\mu$ and unitality of $\mu$ with respect to $\eta$ respectively.
 Composition of functors endows the endofunctor category $\on{Fun}(\cat{A,A})$ of $\cat{A}$ with the structure of a strict monoidal category, and a monad is precisely an algebra in $\on{Fun}(\cat{A,A})$.
\end{definition}

The identity functor on a category, with multiplication and unit provided by the identity transformation, of course forms a monad.

An associative, unital $\Bbbk$-algebra $A$, with multiplication $\mu\from A \otimes A \to A$ and unit element $1$, gives rise to two different monads on $\mathbf{Vec}$: one of them is the functor $A \otimes -\from \mathbf{Vec} \to \mathbf{Vec}$ with multiplication given by $\mu \otimes \blank$ and unit given by the transformation whose components are given by the maps $V \rightarrow A \otimes V$ sending $v \mapsto 1 \otimes v$, and the other defined similarly in terms of tensoring with $A$ {\it from the right}. While the symmetric monoidal structure of $\mathbf{Vec}$ provides a natural isomorphism $A \otimes \blank \xIso \blank \otimes A$, it does not yield an isomorphism of monads---rather, it yields a monad isomorphism $A \otimes \blank \xIso \blank \otimes A^{\on{op}}$.

More generally, as a consequence of the Eilenberg--Watts theorem, any right exact monad $T$ on a category of the form $\on{Mod}(A)$ is given by an associative, unital $\Bbbk$-algebra $B$ equipped with a homomorphism $\phi\from A \to B$ of $\Bbbk$-algebras. The associated monad is given by $B \otimes_{A} \blank$, its multiplication is given by that on $B$, and its unit is given by $\phi \otimes_{A} \blank$. Similarly to the previous paragraph we could instead choose to characterize such monads as those of the form $\blank \otimes_{A} B$. Observe that the homomorphism $\phi$ does not need to be injective.

Finally, a different but still intuitive flavour of monads comes from universal algebra: the tensor algebra construction, the symmetric algebra construction and the alternating (or {\it exterior}) algebra construction provide monads on $\mathbf{Vec}$. In all cases, the unit can be described as ``insertion of generators'' and the multiplication as turning ``tensors of tensors'' into mere tensors by ``unbracketing''. For instance, for the tensor algebra $T(V)$ on a vector space $V$, the map $T(T(V)) \rightarrow T(V)$, is the algebra homomorphism induced by the linear map $\on{id}_{T(V)}$ from the universal property of the tensor algebra $T(T(V))$ on $T(V)$.

Any adjunction gives rise to a monad. Indeed, assume $\functor{F}\from \cat{A} \to \cat{B}$ is left adjoint to $\functor{G}\from \cat{B} \to \cat{A}$, the unit of the adjunction is $\eta\from \on{Id}_{\cat{A}} \Rightarrow \functor{G} \circ \functor{F}$ and the counit of the adjunction is $\varepsilon\from \functor{F} \circ \functor{G} \Rightarrow \on{Id}_{\cat{B}}$. Then the composite $\functor{G} \circ \functor{F}$ is a monad on $\cat{A}$, whose unit is given by $\eta$ (hence the notational convention of denoting units of monads and units of adjunctions by the same symbol $\eta$) and whose counit is given by $\functor{G}\varepsilon\functor{F}$. The string-diagrammatic convention of denoting $\eta$ by a cup and $\varepsilon$ by a cup, realizing the triangle identities as straightening zigzags, offers a more elegant presentation of this monad structure:
\[
      \begin{tikzpicture}[tikzfig]
        \begin{pgfonlayer}{nodelayer}
          \node [style=none] (0) at (1.5, -0.25) {};
          \node [style=none] (1) at (2.5, -0.25) {};
          \node [style=none] (2) at (3.5, -0.25) {};
          \node [style=none] (3) at (4.5, -0.25) {};
          \node [style=none] (4) at (1.5, -0.5) {\tiny$G$};
          \node [style=none] (5) at (2.5, -0.5) {\tiny$F$};
          \node [style=none] (6) at (3.5, -0.5) {\tiny$G$};
          \node [style=none] (7) at (4.5, -0.5) {\tiny$F$};
          \node [style=none] (8) at (2.5, 2) {};
          \node [style=none] (9) at (3.5, 2) {};
          \node [style=none] (10) at (2.5, 2.25) {\tiny$G$};
          \node [style=none] (11) at (3.5, 2.25) {\tiny$F$};
          \node [style=none] (12) at (-2, 1) {};
          \node [style=none] (13) at (-3, 1) {};
          \node [style=none] (14) at (-2, 1.25) {\tiny$F$};
          \node [style=none] (15) at (-3, 1.25) {\tiny$G$};
          \node [style=none] (16) at (-0.5, 2.75) {};
          \node [style=none] (17) at (-0.5, -1) {};
          \node [style=none] (18) at (-4.5, 2.75) {};
          \node [style=none] (19) at (-4.5, -1) {};
          \node [style=none] (20) at (6.5, 2.75) {};
          \node [style=none] (21) at (6.5, -1) {};
          \node [style=none] (22) at (-4.5, -2) {};
          \node [style=none] (23) at (6.5, -2) {};
          \node [style=none] (24) at (-0.5, -2) {};
          \node [style=none] (25) at (-2.5, -1.5) {\scriptsize$\eta\colon \mathrm{Id}_{\mathcal{A}}\Rightarrow G \circ F$};
          \node [style=none] (26) at (3, -1.5) {\scriptsize$G \varepsilon F \colon G\circ F\circ G\circ F \Rightarrow G\circ F$};
        \end{pgfonlayer}
        \begin{pgfonlayer}{edgelayer}
          \draw [style=morphism-edge, in=90, out=90, looseness=2.00] (1.center) to (2.center);
          \draw [style=morphism-edge, in=270, out=90] (0.center) to (8.center);
          \draw [style=morphism-edge, in=90, out=-90] (9.center) to (3.center);
          \draw [style=morphism-edge, in=-90, out=-90, looseness=2.00] (12.center) to (13.center);
          \draw (17.center) to (21.center);
          \draw (21.center) to (20.center);
          \draw (20.center) to (16.center);
          \draw (16.center) to (18.center);
          \draw (18.center) to (19.center);
          \draw (19.center) to (17.center);
          \draw (17.center) to (16.center);
          \draw (19.center) to (22.center);
          \draw (22.center) to (23.center);
          \draw (23.center) to (21.center);
          \draw (17.center) to (24.center);
        \end{pgfonlayer}
      \end{tikzpicture}
    \]
While monads are algebras in $\on{Fun}(\cat{A,A})$, the natural notion of a module over a monad $\functor{T}$ on $\cat{A}$ is not that of a $\functor{T}$-module in $\on{Fun}(\cat{A,A})$. Rather, we have the following:
\begin{definition}\label{Eilenberg--Moore}
 A module over $\functor{T}$ is an object $X$ of $\cat{A}$ together with a morphism $\nabla\from T(X) \to X$ such that
 \begin{enumerate}
  \item $\nabla \circ \functor{T}(\nabla) = \nabla \circ (\mu_{T})_{X}$;
  \item $\nabla \circ (\eta_{T})_{X} = \on{id}_{X}$.
 \end{enumerate}
 The morphism $\nabla$ is referred to as the {\it action} of $\functor{T}$ of $X$, the first condition above is the multiplicativity of the action, and the second is its unitality.
\end{definition}
This simpler notion can be described formally as follows: $\cat{A}$ is a strict module category over $\on{Fun}(\cat{A,A})$, and thus it makes sense to consider modules over $\functor{T}$ in $\cat{A}$. Modules in this latter sense are precisely those of \autoref{Eilenberg--Moore}. For a $\Bbbk$-algebra $A$, modules for the monad $\blank \otimes A$ are precisely right $A$-modules, while left $A$-modules are the modules for the monad $A \otimes \blank$. The modules for the monad given by the tensor algebra construction are precisely the associative unital $\Bbbk$-algebras. Related to this is the alternative (historically more common) terminology for $\functor{T}$-modules, referring to them as {\it algebras over $\functor{T}$}. We will avoid this latter terminology.

We leave it to the reader to spell out the definition of module morphisms. The obtained category of $\functor{T}$-modules is known as the {\it Eilenberg--Moore category} of $\functor{T}$. For that reason, we denote it by $\mathbf{EM}(\functor{T})$. This is non-standard: in category-theoretic texts $\cat{A}^{\functor{T}}$ is preferred, and in many other sources $\on{mod}(\functor{T})$ also features.

Importantly, the functor $\functor{U}^{\functor{T}}\from \mathbf{EM}(\functor{T}) \to \cat{A}$ which forgets the $\functor{T}$-module structure admits a left adjoint $\functor{F}^{\functor{T}}\from \cat{A} \to \mathbf{EM}(\functor{T})$, sending $M \in \cat{A}$ to $(\functor{T}(M), (\mu_{\functor{T}})_{M}\from \functor{T}(\functor{T}(M)) \to \functor{T}(M))$. This is the free $\functor{T}$-module on $M$. Further, $\functor{T} = \functor{U}^{\functor{T}}\circ \functor{F}^{\functor{T}}$ as monads, the latter being equipped with monad structure coming from the adjunction $\functor{F}^{\functor{T}} \dashv \functor{U}^{\functor{T}}$.

For an adjunction $(\functor{F,G}, \eta, \varepsilon)$ as above, there is a {\it canonical comparison functor} $\functor{K}\from \cat{B} \to \mathbf{EM}(\functor{G}\circ \functor{F})$, sending $X$ to $\functor{G}(X) \in \cat{A}$ together with the $(\functor{G}\circ \functor{F})$-action given by $(\functor{G}\circ\functor{F})(\functor{G}(X)) \xrightarrow{\functor{G}(\varepsilon_{X})} \functor{G}(X)$. For a monad $\functor{T}$ and the adjunction $\functor{F}^{\functor{T}} \dashv \functor{U}^{\functor{T}}$ of the previous paragraph, we have $\functor{K} = \on{Id}_{\mathbf{EM}(\functor{T})}$. In particular, the comparison functor is an equivalence.

For a non-trivial example, consider an
additive $\on{Hom}$-finite
category $\cat{B}$ and an object $Y \in \cat{B}$. The functor $\on{Hom}_{\cat{B}}(Y,-)\from \cat{B} \to \mathbf{vec}$ admits a left adjoint $\functor{F}$, which sends the $m$-dimensional space $\Bbbk^{\oplus m}$ to $Y^{\oplus m}$. More elegantly, for $V \in \mathbf{vec}$, we have $\on{Hom}_{\cat{B}}(F(V),Z) \simeq \on{Hom}_{\Bbbk}(V, \on{Hom}_{\cat{B}}(Y,Z))$ naturally in $Z$. This justifies the notation $V \otimes_{\Bbbk} Y := \functor{F}(V)$; more convincingly still, $\blank \kotimes \blank$ defines a $\mathbf{vec}$-module category structure on $\cat{B}$. The monad $\on{Hom}_{\cat{B}}(Y,\blank) \circ (\blank \otimes_{\Bbbk} Y)$ is isomorphic to $\blank \otimes_{\Bbbk} \on{Hom}_{\cat{B}}(Y,Y)$, and the canonical comparison functor is in fact the functor
\[
\begin{aligned}
 \cat{B} &\rightarrow \on{Mod}(\on{End}_{\cat{B}}(Y)) \\
 Z &\mapsto \on{Hom}_{\cat{B}}(Y,Z)
\end{aligned}
\]
 Assume now that $\cat{B}$ is abelian. Then the above functor is an equivalence if and only if $Y$ is a projective generator. Being projective means that $\on{Hom}_{\cat{B}}(Y,\blank)$ is exact, while being a generator implies that $\on{Hom}_{\cat{B}}(Y,\blank)$ is faithful. In fact by \cite[Lemma~4.3]{BZBJ}, if $(\functor{F,G})$ is an adjoint pair of functors of {\it abelian} categories, then the canonical comparison functor $\functor{K}$ is an equivalence if and only if $\functor{G}$ is exact and faithful.

 Generally, if the comparison functor $\functor{K}$ is an equivalence, we say that $\functor{G}$ is {\it monadic}, and also that the adjunction $\functor{F}\dashv \functor{G}$ is monadic. Monadic adjunctions provide a good formalization of the intuitive notion of a free-forgetful adjunction.
 The previous paragraph entails that the monad $\functor{G}\circ \functor{F}$ arising from a monadic adjunction of abelian categories is necessarily a right exact functor---indeed, the Eilenberg--Moore category of a monad on an abelian category is itself abelian if and only if the monad is right exact. Of course, not every monad on an abelian category is such: for a coalgebra $C$ over a commutative ring $R$, the comultiplication $\Delta\from C \to C \otimes_{R} C$ yields maps
 \[
  \on{Hom}_{R}(C,\on{Hom}_{R}(C,M)) \xiso \on{Hom}_{\Bbbk}(C \otimes_{R} C, M) \xrightarrow{\blank\circ \Delta} \on{Hom}_{R}(C,M),
 \]
  the first factor given by the tensor-hom adjunction. These maps provide the multiplication for a monad structure on $\on{Hom}_{R}(C,\blank)$, and if $C$ is not projective over $R$, this monad is not right exact. The modules over this monad, given by $R$-modules equipped with structured maps $\on{Hom}_{R}(C,M)\rightarrow M$, are known as {\it contramodules} over $C$. Contramodules form interesting non-abelian exact categories with many applications, see \cite{Po}.

  \subsection{Hopf monads}

  For a $\Bbbk$-algebra $A$, {\it Tannakian reconstruction} yields a bijective correspondence between monoidal structures on $A\text{\rm -}\!\on{Mod}$ such that the forgetful functor $\functor{U}\from A\text{\rm -}\!\on{Mod} \to \mathbf{Vec}$ is strict monoidal, and bialgebra structures on $A$. A bialgebra $A$ is Hopf if and only if $A\text{\rm -}\!\on{Mod}$ and $\functor{U}$ are additionally {\it closed monoidal} --- for $A$-modules $M,N$, the space $\on{Hom}_{\Bbbk}(M,N)$ is an $A$-module yielding an adjunction $M \otimes_{\Bbbk} \blank \dashv \on{Hom}_{\Bbbk}(M,\blank)$ of endofunctors of $A\text{\rm -}\!\on{Mod}$ which is compatible with $\functor{U}$. It should be noted here that by definition, a bialgebra $A$ is Hopf if its identity morphism admits an inverse with respect to the convolution structure on $\on{End}_{\Bbbk}(A)$, and this is of course a property of, rather than a structure on, a bialgebra.

  The same correspondence remains valid if we replace $\mathbf{Vec}$ with a symmetric monoidal category $\cat{C}$, working with Hopf algebras internal to $\cat{C}$ and forgetful functors to $\cat{C}$.

  To answer the analogous question for monads, recall that a functor $\functor{F}\from \cat{B} \to \cat{D}$ of monoidal categories is said to be {\it oplax monoidal} if it is equipped with maps $\Delta_{X,Y}\from \functor{F}(X \otimes Y) \to \functor{F}(X)\otimes \functor{F}(Y)$ natural in $X,Y$, and a morphism  $\epsilon\from \functor{F}(\mathbb{1}_{\cat{B}}) \to \mathbb{1}_{\cat{D}}$, satisfying coassociativity and counitality axioms. An oplax monoidal transformation $\sigma\from \functor{F}\Rightarrow \functor{F}'$ of such functors is a transformation satisfying $(\sigma_{X}\otimes \sigma_{Y}) \circ \Delta^{\functor{F}}_{X,Y} = \Delta^{\functor{F'}}_{X,Y}\circ \sigma_{X\otimes Y}$. A monad is said to be oplax monoidal if its underlying functor is oplax monoidal, and both its multiplication and unit are oplax monoidal transformations. For a finite-dimensional vector space $V$, there is a one-to-one correspondences between oplax monoidal structures on $V \kotimes \blank$ and coalgebra structures on $V$. It sends an oplax monoidal structure $\Delta$ to an obvious composite of $\Delta_{\Bbbk,\Bbbk}$ and unitors for $\mathbf{Vec}$. Given a $\Bbbk$-algebra $A$ which is simultaneously a $\Bbbk$-coalgebra, the compatibility of multiplication and comultiplication required in the definition of a bialgebra is asking precisely for the two to equip $A \otimes \blank$ with the structure of an oplax monoidal monad on $\mathbf{Vec}$.

  As a special case of the results of \cite{Ke}, the left adjoint $\functor{F}$ of a (strong) monoidal functor $\functor{G}$, if it exists, is automatically oplax monoidal:
  \[
   \functor{F}(X \otimes Y) \xrightarrow{\functor{F}(\eta_{X}\otimes \eta_{Y})} \functor{F}(\functor{GF}(X) \otimes \functor{GF}(Y)) \xrightarrow{\simeq} \functor{F}(\functor{G}(\functor{F}(X)\otimes \functor{F}(Y))) \xrightarrow{\varepsilon_{\functor{F}(X)\otimes \functor{F}(Y)}} \functor{F}(X) \otimes \functor{F}(Y)
  \]
  Now we may state the result of \cite{BV} identifying the monads playing the role analogous to bialgebras and Hopf algebras. For a monad $\functor{T}$ on a monoidal category $\cat{A}$, there is a bijective correspondence between monoidal structures on $\mathbf{EM}(\functor{T})$ such that the forgetful functor $\functor{U}\from \mathbf{EM}(\functor{T}) \to \cat{A}$ is strict monoidal, and oplax monoidal monad structures on $\functor{T}$. The category $\mathbf{EM}(\functor{T})$ and the functor $\functor{U}$ are closed if and only if $\functor{T}$ is Hopf, i.e. if the following maps, known as the {\it fusion operators of $\functor{T}$} are invertible:
  \[
  \begin{aligned}
   &\functor{T}(V \otimes \functor{T}(W)) \xrightarrow{\Delta_{V,\functor{T}(W)}} \functor{T}(V) \otimes \functor{T}^{2}(W) \xrightarrow{\functor{T}(V)\otimes \mu_{W}} \functor{T}(V \otimes \functor{T}(W)) \\
   &\functor{T}(\functor{T}(V)\otimes W) \xrightarrow{\Delta_{\functor{T}(V),W}} \functor{T}^{2}(V) \otimes \functor{T}(W) \xrightarrow{\mu_{V}\otimes \functor{T}(W)} \functor{T}(V \otimes \functor{T}(W)).
  \end{aligned}
  \]

\subsection{Graded spaces}

 Given a set $I$, denote the category of vector spaces graded  by $I$ by $\mathbf{Vec}^{I}$. If $I$ is finite,
 then there are equivalences $\mathbf{Vec}^{I} \simeq \on{Mod}(\prod_{i \in I} \Bbbk) \simeq \on{Comod}(\coprod_{i \in I} \Bbbk)$. If $I$ is infinite, then the second equivalence still holds, while the first fails: as  a consequence of a classical result, \cite[Theorem~36]{St}, the algebra $\prod_{i \in I} \Bbbk$ contains maximal ideals coming from non-principal ultrafilters on $I$, and hence $\on{Mod}(\prod_{i \in I}\Bbbk)$ has more simple objects than $\mathbf{Vec}^{I}$. While not relevant to our application of $\mathbf{Vec}^{I}$, the reader might find the following observation useful: the dichotomy between algebras and coalgebras can be traced back to the fact that the $\Bbbk$-linear tensor product commutes with infinite coproducts but not infinite products. We now make this claim precise using monads.

 For a set $J$, the functor $\functor{W}: \mathbf{Vec} \rightarrow \mathbf{Vec}^{J}$ sending $U$ to the $J$-graded space $(U)_{j \in J}$, all of whose homogeneous components are set to $U$, admits a right adjoint $\functor{M}$ defined by $\functor{M}((V_{j})_{j \in J}) = \prod_{j \in J} V_{j}$. Indeed, the $\on{Hom}$-bijection follows directly from the universal property of products:
 \[
 \on{Hom}_{\Bbbk}(U, \prod_{j \in J}V_{j}) \simeq \prod_{j\in J}\on{Hom}_{\Bbbk}(U, V_{j}) \simeq \on{Hom}_{\mathbf{Vec}^{J}}(\functor{W}(U), (V_{j})_{j \in J}).
 \]
 Since $\functor{M}$ is faithfully exact, it is monadic. The universal property of products equips the monad $\functor{MW} = (\blank)^{J}$ with a natural transformation $U \kotimes V^{J} \rightarrow (U\otimes V)^{J}$. Setting $V = \Bbbk$, this transformation yields a morphism of monads $\blank \kotimes \Bbbk^{J}\rightarrow (\blank \otimes \Bbbk)^{J} = (\blank)^{J}$. Since $\blank \kotimes \blank$ commutes only with finite products, this is an isomorphism of monads if only if $J$ is finite. In that case we obtain an induced isomorphism of categories $\coprod_{j \in J} \mathbf{Vec} \simeq \mathbf{Vec}^{J} \simeq \mathbf{EM}((\blank)^{J}) \simeq \mathbf{EM}(\blank \kotimes \Bbbk^{J}) = \on{Mod}(\Bbbk^{J})$. If $J$ is infinite we only obtain a restriction functor: $\mathbf{Vec}^{J} \simeq \mathbf{EM}((\blank)^{J}) \rightarrow \on{Mod}(\Bbbk^{J})$, which, as observed above, is not essentially surjective.

 The reason why even in the infinite case we still have $\mathbf{Vec}^{I} \simeq \on{Comod}(\coprod_{i \in I}\Bbbk)$ is because the left adjoint $\functor{S}$ of $\functor{W}$, given by $\functor{S}((V_{j})_{j \in J}) = \coprod_{j \in J} V_{j}$ yields a {\it comonadic} adjunction, for which the comparison maps $(U\kotimes V)^{\oplus J} \rightarrow U \kotimes V^{\oplus J}$ are invertible by coproduct-preservation of $\blank \kotimes \blank$, inducing an isomorphism of comonads $(\blank)^{\oplus J} \simeq (\blank \kotimes \Bbbk)^{\oplus J} \simeq \blank \kotimes \Bbbk^{\oplus J}$, and further an isomorphism of Eilenberg--Moore categories. The claim follows from $\mathbf{EM}(\blank \kotimes \Bbbk^{\oplus J}) \simeq \on{Comod}(\Bbbk^{\oplus J})$

\subsection{Matrices of vector spaces}

Let $\mathbf{Add}$ denote the $2$-category of categories of the form $\mathbf{Vec}^{I}$ for a set $I$, (small) coproduct-preserving functors and natural transformations. Recall that $\mathbf{Vec}^{I}$ is the free cocompletion of $\mathbf{vec}^{I}$ under (small) coproducts.\footnote{It coincides with the perhaps more familiar free cocompletions under filtered and small colimits.} Hence, for any category $\cat{B}$ admitting (small) coproducts, precomposing with the functor $\mathbf{vec}^{I} \hookrightarrow \mathbf{Vec}^{I}$ induces an equivalence $\mathbf{Add}(\mathbf{Vec}^{I},\cat{B}) \xiso \mathbf{Cat}(\mathbf{vec}^{I},\cat{B})$.

For $i \in I$, denote by $\Bbbk_{i}$ the one-dimensional $I$-graded space concentrated in degree $i$. Since any finite-dimensional $I$-graded space is a finite direct sum of those of the form $\Bbbk_{i}$ for some $i \in I$, we find that a functor from $\mathbf{vec}^{I}$ is determined by the images of the simple objects $\Bbbk_{i}, i \in I$. Combining the two observations above, we find the equivalence
\begin{equation}\label{coproductfunctors}
\begin{aligned}
 \mathbf{Add}(\mathbf{Vec}^{I},\mathbf{Vec}^{J}) &\xiso \mathbf{Add}(\mathbf{vec}^{I},\mathbf{Vec}^{J}) \simeq \mathbf{Fun}(I,\mathbf{Vec}^{J}) \simeq \mathbf{Vec}^{I\times J}. \\
 \functor{F} &\longmapsto \functor{F}_{|\mathbf{vec}^{I}} \longmapsto (i \longmapsto \functor{F}(\Bbbk_{i})) \longmapsto (\functor{F}(\Bbbk_{i})_{j})_{i \in I, j \in J}
\end{aligned}
\end{equation}
A quasi-inverse to \eqref{coproductfunctors} takes a collection $(U_{ij})_{i,j}$ of vector spaces, and defines a functor $\functor{U}: \mathbf{Vec}^{J} \rightarrow \mathbf{Vec}^{I}$ by extending the assignment $\functor{U}(\Bbbk_{j})_{i} := U_{ij}$ to arbitrary coproducts, thus obtaining a coproduct-preserving functor.

 Observe that we have
 \[
  \functor{U}(V) = \coprod_{j} U_{ij}\otimes V_{j}.
 \]
 In this sense, $\functor{U}$ is defined by {\it matrix multiplication.}

 \begin{definition}
  Given sets $I,J$, we define a {\it $\mathbf{Vec}$-matrix of size $I\times J$} as a collection of vector spaces indexed by $I\times J$. Equivalently, such a matrix is an object of $\mathbf{Vec}^{I\times J}$.
 \end{definition}

 The observation of \eqref{coproductfunctors} that the functor category $\mathbf{Add}(\mathbf{Vec}^{I},\mathbf{Vec}^{J})$ can be studied via matrices is often used implicitly, as e.g. in \cite{EO}. We now give a formal account of the correspondence between functor composition and matrix multiplication---this too is a classical construction, present already in \cite{CKW}.

 \begin{definition}
  We define the bicategory $\mathbf{Mat}$ as follows:
  \begin{enumerate}
   \item Its objects are small sets.
   \item For small sets $I,J$, we define the $\on{Hom}$-category $\mathbf{Mat}(I,J)$ as $\mathbf{Vec}^{I \times J}$.
   \item The composition functor is given by matrix multiplication: for $U \in \mathbf{Mat}(I,J)$ and $V \in \mathbf{Mat}(J,K)$, we define
   \[
    (V \circ U)_{ik} = \coprod_{j \in J} V_{jk} \kotimes U_{ij}.
   \]
  \end{enumerate}
  The unit $1$-morphism for a set $I$ is the $I\times I$-identity matrix $(\Bbbk^{\delta_{ii'}})_{i,i' \in I}$ and the coherence $2$-morphisms in $\mathbf{Mat}$ are inherited from those for the $\Bbbk$-linear tensor product in the obvious way.
 \end{definition}

  \begin{proposition}\label{functorsmatrices}
  Fix a singleton $\setj{\ast}$. The $\on{Hom}$-pseudofunctor $\mathbf{Mat}(\setj{\ast},-): \mathbf{Mat} \rightarrow \mathbf{Add}$ is locally an equivalence---the functors
  \[
   \mathbf{Mat}(\setj{\ast},\blank)_{I,J}: \mathbf{Mat}(I,J) \rightarrow \mathbf{Add}(\mathbf{Mat}(\setj{\ast},I),\mathbf{Mat}(\setj{\ast},J))
  \]
   are equivalences of categories.
 \end{proposition}

 \begin{proof}
  The pseudofunctor $\mathbf{Mat}(\setj{\ast},\blank)$ sends $I$ to $\mathbf{Mat}(\setj{\ast},I)= \mathbf{Vec}^{\setj{\ast}\times I}\simeq \mathbf{Vec}^{I}$, and it sends a matrix $U$ to the functor easiest described as the composite
  \begin{equation}\label{matrixreduction}
  \begin{aligned}
   \mathbf{Vec}^{\setj{\ast}\times I} \xiso &\mathbf{Vec}^{I} \xrightarrow{U\circ \blank} \mathbf{Vec}^{J} \xiso \mathbf{Vec}^{\setj{\ast}\times J}. \\
   &(V_{i})_{i} \mapsto \functor{U}(V) = (\coprod_{i}U_{ji}\kotimes V_{i})_{j}
  \end{aligned}
  \end{equation}
  Hence it is well-defined. It remains to observe that the composite functor
  \[
   \mathbf{Mat}(I,J) \xrightarrow{\mathbf{Mat}(\setj{\ast},\blank)_{I,J}} \mathbf{Add}(\mathbf{Mat}(\setj{\ast},I),\mathbf{Mat}(\setj{\ast},J)) \simeq \mathbf{Add}(\mathbf{Vec}^{I},\mathbf{Vec}^{J})
  \]
 is previously described quasi-inverse to \eqref{coproductfunctors}.
 \end{proof}

 \section{Locally unital algebras as monads}\label{sec:locallyunital}

 Yet another way to realize $\mathbf{Vec}^{J}$ is as the category of modules over the locally unital algebra
$\coprod_{j \in J} \Bbbk e_{j}$ with local units $e_{j}$. As such, one can think of it as the path algebra of a discrete quiver whose vertex set is $J$. We will now use \autoref{functorsmatrices} to show that locally unital algebras too can be expressed in terms of monads.

 \begin{definition}
 Let $A$ be a (not necessarily unital) associative $\Bbbk$-algebra. We say that $A$ {\it has local units} if there exists a set of mutually orthogonal idempotents $\setj{e_{i} \; | \; i \in I}$ in $A$ for which the inclusion $\sum_{i,j \in I} e_{i}Ae_{j} \hookrightarrow A$ is an isomorphism.
 Note that the sum $\sum_{i,j \in I} e_{i}Ae_{j}$ is necessarily direct, so we have $A \simeq \bigoplus_{i,j \in I} e_{i}Ae_{j}$.
 A {\it locally unital algebra} is an algebra which has local units, equipped with a choice of a set of local units as above.
 \end{definition}

 We choose our terminology so that the monads we consider correspond to locally unital algebras---the monadic point of view requires a choice of local units, since this choice serves as the unit transformation for the monad.

 \begin{proposition}\label{locallyunitalmatrix}
  A locally unital algebra $A$ with a set of local units $\setj{e_{i} \; | \; I}$ is the same as an algebra in the monoidal category of $I\times I$-matrices equipped with matrix multiplication.
 \end{proposition}

 \begin{proof}
  The decomposition $A = \coprod_{i,j} e_{i}Ae_{j}$ allows us to rewrite the multiplication of $A$ as a collection of maps $(\mu_{i,j,k}: e_{j}Ae_{k} \otimes e_{i}Ae_{j} \rightarrow e_{i}Ae_{k})_{i,j,k}$. Defining a matrix by $A_{ij} := e_{i}Ae_{j}$, a multiplication on $(A_{ij})$ consists of maps $(\mu_{ik}:\coprod_{j} A_{ij} \otimes A_{jk} \rightarrow A_{ik})_{i,k}$ whose components can be set precisely to $\mu_{i,j,k}$. The unit for the algebra structure on $(A_{ij})$ consists of a morphism $\eta: (\Bbbk^{\delta_{ij}}) \rightarrow (A_{ij})$, hence of a collection of morphisms $\Bbbk \rightarrow A_{ii}$ for all $i$. We choose the morphism sending $1$ to $e_{i}$. Clearly, the associativity and unitality constraints on $(A_{ij})$ correspond precisely to those on $A$, and this construction can be reversed, yielding a bijective correspondence.
 \end{proof}

 \begin{corollary}
 A locally unital algebra $A$ with a set of local units $\setj{e_{i} \; | \; I}$ is the same as a coproduct-preserving monad on $\mathbf{Vec}^{I}$. The functor underlying the monad corresponding to $A$ is given by $\functor{T}_{A}(\Bbbk_{i})_{j} = A_{ij}$. The algebra obtained from a monad $\functor{T}$ is $\coprod_{i,j} \functor{T}(\Bbbk_{i})_{j}$ with units obtained from $\eta: \on{Id}_{\mathbf{Vec}^{I}} \Rightarrow \functor{T}$ as $e_{i} := (\eta)_{\Bbbk_{i}}(1)$.
 \end{corollary}

 \begin{proof}
  From the biequivalence of \autoref{functorsmatrices} we find a monoidal equivalence $\mathbf{Add}(\mathbf{Vec}^{I},\mathbf{Vec}^{I}) \simeq \mathbf{Mat}(I,I)$, the monoidal structure on the former given by composition and on the latter by matrix multiplication. The algebras in the former are precisely cocontinuous monads on $\mathbf{Vec}^{I}$, so the identification of \autoref{locallyunitalmatrix} extends to that claimed here.
 \end{proof}

\section{Hopf monads on graded spaces}\label{sec:characterization}

If $G$ is a group, then $\mathbf{Vec}^{G}$ is a symmetric monoidal category. An oplax monoidal monad on $\mathbf{Vec}^{G}$ is a locally unital algebra with local units labelled by elements of $G$, and additional structure corresponding to the oplax monoidal structure, which in particular takes into account the multiplication on $G$. We now aim to describe this additional structure.

 Let $\functor{T}$ be a cocontinuous monad on $\mathbf{Vec}^{I}$. An oplax monoidal structure on $\functor{T}$ corresponds to a collection of maps
 \[
 \Delta_{g,g'}: \functor{T}(\Bbbk_{g\cdot g'}) \rightarrow \functor{T}(\Bbbk_{g})\otimes \functor{T}(\Bbbk_{g'}).
 \]
 For a fixed homogeneous component at $h \in G$ we find a linear map
 \[
 \Delta_{g,g';h}: \functor{T}(\Bbbk_{g\cdot g'})_{h} \rightarrow (\functor{T}(\Bbbk_{g})\otimes \functor{T}(\Bbbk_{g'}))_{h} = \coprod_{h=h'\cdot h''} \functor{T}(\Bbbk_{g})_{h'} \otimes \functor{T}(\Bbbk_{g'})_{h''}.
 \]

 By postcomposing with the canonical embedding
 \[
 \coprod_{h=h'\cdot h''} \functor{T}(\Bbbk_{g})_{h'} \otimes \functor{T}(\Bbbk_{g'})_{h''} \rightarrow \prod_{h=h'\cdot h''} \functor{T}(\Bbbk_{g})_{h'} \otimes \functor{T}(\Bbbk_{g'})_{h''}
 \]
 we may of course consider instead the collection of maps
 \[
 \setj{\Delta_{g,g';h',h''}: \functor{T}(\Bbbk_{g\cdot g'})_{h'\cdot h''} \rightarrow \functor{T}(\Bbbk_{g})_{h'} \otimes \functor{T}(\Bbbk_{g'})_{h''} \; | \; g,g'}
 \]
 obtained by postcomposing further with the projections of the direct product,
  while keeping in mind the requirement that for a fixed $v \in \functor{T}(\Bbbk_{g\cdot g'})_{h}$ there should be at most finitely many $h',h''$ such that $h'\cdot h'' = h$ and $\Delta_{g,g';h',h''}(v) \neq 0$. We may then write
  \[
   \Delta_{g,g',h} = (\Delta_{g,g',h',h''})_{h = h'\cdot h''}.
  \]
 The coassociativity axiom for an oplax monoidal structure then amounts to the equality
 \begin{equation}\label{coassociativity}
 (\Delta_{x,y,v',v''} \otimes \on{id})_{v=v'\cdot v''} \circ (\Delta_{x\cdot y,z,v,w})_{u=v\cdot w} = (\on{id}\otimes \Delta_{y,z,w',w''})\circ \Delta_{x,y\cdot z,v,w}
 \end{equation}
 for all $x,y,z,u$, as linear maps from $\functor{T}(\Bbbk_{x\cdot y\cdot z})_{u}$ to $\coprod_{u = u'+u''+u'''} \functor{T}(\Bbbk_{x})_{u'}\kotimes \functor{T}(\Bbbk_{y})_{u''} \kotimes \functor{T}(\Bbbk_{z})_{u'''}$, the latter being the degree $u$ component of $\functor{T}(\Bbbk_{x})\otimes \functor{T}(\Bbbk_{y})\otimes \functor{T}(\Bbbk_{z})$.

 The counit for the oplax monoidal structure is a morphism $\functor{T}(\Bbbk_{e}) \rightarrow \Bbbk_{e}$, thus a linear map $\epsilon: \functor{T}(\Bbbk_{e})_{e} \rightarrow \Bbbk$. The counitality axiom for the oplax monoidal structure then amounts to
 \[
  (\functor{T}(\Bbbk_{x})_{y} \otimes \epsilon) \circ \Delta_{x,e,y,e} = \on{id}_{\functor{T}(\Bbbk_{x})_{y}} = (\epsilon \otimes \functor{T}(\Bbbk_{x})_{y}) \circ \Delta_{e,x,e,y}.
 \]

  The multiplication $\mu$ of $\functor{T}$ being an oplax monoidal transformation amounts to the commutativity of the square
\[\begin{tikzcd}
	{\functor{T}^{2}(\Bbbk_{g}\otimes \Bbbk_{g'})} & {\functor{T}(\functor{T}(\Bbbk_{g})\otimes \functor{T}(\Bbbk_{g'}))} \\
	& {\functor{T}^{2}(\Bbbk_{g})\otimes \functor{T}^{2}(\Bbbk_{g'})} \\
	{\functor{T}(\Bbbk_{g}\otimes \Bbbk_{g'})} & {\functor{T}(\Bbbk_{g})\otimes \functor{T}(\Bbbk_{g'})}
	\arrow["{\functor{T}(\Delta_{\Bbbk_{g},\Bbbk_{g'}})}", from=1-1, to=1-2]
	\arrow["{\mu_{\Bbbk_{g}\otimes \Bbbk_{g'}}}"', from=1-1, to=3-1]
	\arrow["{\Delta_{\functor{T}(\Bbbk_{g}),\functor{T}(\Bbbk_{g'})}}", from=1-2, to=2-2]
	\arrow["{\mu_{\Bbbk_{g}}\otimes \mu_{\Bbbk_{g'}}}", from=2-2, to=3-2]
	\arrow["{\Delta_{\Bbbk_{g},\Bbbk_{g'}}}"', from=3-1, to=3-2]
\end{tikzcd}\]
We first observe $\Bbbk_{g}\otimes \Bbbk_{g'} = \Bbbk_{g\cdot g'}$, and then expand the objects and morphisms in the diagram at their respective homogeneous components of degree $x$. We find
\[\begin{tikzcd}
	{\functor{T}^{2}(\Bbbk_{g\cdot g'})_{x} } & {\functor{T}(\Bbbk_{g\cdot g'})_{x}} & {\left(\functor{T}(\Bbbk_{g})\otimes \functor{T}(\Bbbk_{g'})\right)_{x}} \\
	{\coprod_{y} \functor{T}(\Bbbk_{g\cdot g'})_{y} \kotimes \functor{T}(\Bbbk_{y})_{x}} & {\functor{T}(\Bbbk_{g\cdot g'})_{x}} & {\coprod_{x'\cdot x'' = x} \functor{T}(\Bbbk_{g})_{x'} \kotimes \functor{T}(\Bbbk_{g'})_{x''}}
	\arrow["{\mu_{\Bbbk_{g}\otimes \Bbbk_{g'}}}", from=1-1, to=1-2]
	\arrow["{=}"{marking, allow upside down}, draw=none, from=1-1, to=2-1]
	\arrow["{\Delta_{\Bbbk_{g},\Bbbk_{g'}}}", from=1-2, to=1-3]
	\arrow["{=}"{marking, allow upside down}, draw=none, from=1-2, to=2-2]
	\arrow["{=}"{marking, allow upside down}, draw=none, from=1-3, to=2-3]
	\arrow["{(\mu_{g\cdot g',y,x})_{y}}", from=2-1, to=2-2]
	\arrow["{\Delta_{g,g',x}}", from=2-2, to=2-3]
\end{tikzcd}\]
for the down-then-right path, and
\[\begin{tikzcd}
	{\functor{T}^{2}(\Bbbk_{g\cdot g'})_{x} } & {\coprod_{y} \functor{T}(\Bbbk_{g\cdot g'})_{y} \kotimes \functor{T}(\Bbbk_{y})_{x}} \\
	{\functor{T}(\functor{T}(\Bbbk_{g})\otimes \functor{T}(\Bbbk_{g'}))_{x}} & {\coprod_{y} \coprod_{y'\cdot y'' = y} \functor{T}(\Bbbk_{g})_{y'}\kotimes \functor{T}(\Bbbk_{g'})_{y''}\kotimes \functor{T}(\Bbbk_{y})_{x}} \\
	& {\coprod_{y} \coprod_{y'\cdot y'' = y} \functor{T}(\Bbbk_{g})_{y'}\kotimes \functor{T}(\Bbbk_{g'})_{y''}\kotimes \coprod_{x'\cdot x'' = x}\functor{T}(\Bbbk_{y'})_{x'}\kotimes \functor{T}(\Bbbk_{y''})_{x''}} \\
	& {\coprod_{y',y''} \functor{T}(\Bbbk_{g})_{y'}\kotimes \functor{T}(\Bbbk_{g'})_{y''}\kotimes \coprod_{x'\cdot x'' = x}\functor{T}(\Bbbk_{y'})_{x'}\kotimes \functor{T}(\Bbbk_{y''})_{x''}} \\
	{\left(\functor{T}^{2}(\Bbbk_{g})\otimes \functor{T}^{2}(\Bbbk_{g'})\right)_{x}} & {\coprod_{x'\cdot x'' = x} \left(\coprod_{y'}\functor{T}(\Bbbk_{g})_{y'}\kotimes \functor{T}(\Bbbk_{y'})_{x'} \right) \kotimes \left(\coprod_{y''}\functor{T}(\Bbbk_{g'})_{y''} \kotimes \functor{T}(\Bbbk_{y''})_{x''}\right)} \\
	{\left(\functor{T}(\Bbbk_{g})\otimes \functor{T}(\Bbbk_{g'})\right)_{x}} & {\coprod_{x'\cdot x'' = x} \functor{T}(\Bbbk_{g})_{x'} \kotimes \functor{T}(\Bbbk_{g'})_{x''}}
	\arrow["{=}"{marking, allow upside down}, draw=none, from=1-1, to=1-2]
	\arrow["{\functor{T}(\Delta_{\Bbbk_{g},\Bbbk_{g'}})_{x}}", from=1-1, to=2-1]
	\arrow["{\coprod_{y}(\Delta_{g,g',y}\kotimes \functor{T}(\Bbbk_{y})_{x})}", from=1-2, to=2-2]
	\arrow["{=}"{marking, allow upside down}, draw=none, from=2-1, to=2-2]
	\arrow["{(\Delta_{\functor{T}(\Bbbk_{g}),\functor{T}(\Bbbk_{g'})})_{x}}", from=2-1, to=5-1]
	\arrow["{\coprod_{y} \coprod_{y'\cdot y'' = y} \functor{T}(\Bbbk_{g})_{y'}\kotimes \functor{T}(\Bbbk_{g'})_{y''}\kotimes \Delta_{y',y'',x}}", from=2-2, to=3-2]
	\arrow["{=}", from=3-2, to=4-2]
	\arrow["\simeq", from=4-2, to=5-2]
	\arrow["{=}"{description}, draw=none, from=5-1, to=5-2]
	\arrow["{\left(\mu_{\Bbbk_{g}}\otimes \mu_{\Bbbk_{g'}}\right)_{x}}", from=5-1, to=6-1]
	\arrow["{\coprod_{x'\cdot x'' = x} (\mu_{g,y',x'})_{y'} \kotimes (\mu_{g',y'',x''})_{y''}}", from=5-2, to=6-2]
	\arrow["{=}", draw=none, from=6-1, to=6-2]
\end{tikzcd}\]
for the right-then-down path.
Identifying elements of coproducts with finitely supported elements of products, we arrive at the following equation:
\begin{equation}\label{bialgebraaxiom}
 (\Delta_{g,g';x',x''})_{x=x'\cdot x''} \circ \mu_{g\cdot g',y,x} = \big(
 (\mu_{g,y',x'}\otimes \mu_{g',y'', x''}) \circ
 (\on{id} \otimes \mathbf{b} \otimes \on{id}) \circ
 (\Delta_{g,g',y',y''}\otimes \Delta_{y',y'',x',x''})
 \big)_{x=x'\cdot x'' ; y = y'\cdot y''}
\end{equation}

The oplax monoidality of the unit transformation is given by the equality of $\eta_{x} \otimes \eta_{y}$ and $\Delta_{x,y} \circ \eta_{x\cdot y}$ as maps from $\functor{T}(\Bbbk_{x\cdot y})$ to $\functor{T}(\Bbbk_{x})\otimes \functor{T}(\Bbbk_{y})$, which is equivalent to the equation
\[
 \eta_{x}\otimes \eta_{y} = \Delta_{x,y,x,y} \circ \eta_{x\cdot y}.
\]

\begin{theorem}\label{mainresult}
 A coproduct-preserving oplax monoidal monad on $\mathbf{Vec}^{G}$ is the same as a locally unital algebra $A$ with units $\setj{e_{g} \; | \; g \in G}$ equipped with maps $\Delta_{x,y,z,w}: e_{x\cdot y}Ae_{z\cdot w} \rightarrow e_{x}Ae_{z}\otimes e_{y}Ae_{w}$ and a map $e_{1}Ae_{1} \rightarrow \Bbbk$ such that:
 \begin{enumerate}
  \item For every $x,y,u \in G$ and every $a \in e_{x\cdot y}Ae_{u}$ there is at most finitely many $z,w \in G$ such that $u = z\cdot w$ and $\Delta_{x,y,z,w}(a) \neq 0$.
  \item \autoref{coassociativity} holds as maps from $e_{x\cdot y \cdot y z}Ae_{u}$ to $\coprod_{u=u\cdot u' \cdot u''\cdot u'''} e_{x}Ae_{u'} \otimes e_{y}Ae_{u''} \otimes e_{z}Ae_{u'''}$.
  \item $e_{x}Ae_{y} \xrightarrow{\Delta_{1,x,1,y}} e_{1}Ae_{1}\otimes e_{x}Ae_{y} \xrightarrow{\epsilon \otimes e_{x}Ae_{y}} e_{x}Ae_{y}$ is identity, and so is $e_{x}Ae_{y} \xrightarrow{\Delta_{x,1,y,1}} e_{x}Ae_{y}\otimes e_{1}Ae_{1} \xrightarrow{e_{x}Ae_{y} \otimes \epsilon} e_{x}Ae_{y}$.
  \item \autoref{bialgebraaxiom} holds as equality of linear maps from $e_{g\cdot g'}Ae_{y} \otimes e_{y}Ae_{x}$ to $\coprod_{x'\cdot x''=x} e_{g}Ae_{x'}\otimes e_{g'}Ae_{x''}$.
  \item $\Delta_{x,y,x,y}(e_{x\cdot y}) = e_{x}\otimes e_{y}$.
  \end{enumerate}
\end{theorem}

\section{\texorpdfstring{$\dotu$ as a Hopf monad}{Uq(g)-dot as a Hopf monad}}\label{sec:reptheory}

Let $\Bbbk = \mathbb{Q}(q)$, let $\mathfrak{g}$ be a symmetrizable Kac--Moody algebra.
Let $\Lambda$ denote the weight lattice for $\mathfrak{g}$, $\Phi^{\vee}$ denote the set of its coroots,
and let $\justu$ be the associated quantum enveloping algebra, see \cite{Lu},\cite{HK}. Let $\wmod$ be the full subcategory of $\justu\text{\rm -}\!\on{Mod}$ consisting of weight $\justu$-modules with integral support. This category is closed under kernels and cokernels in $\justu\text{\rm -}\!\on{Mod}$, hence it is abelian and its inclusion in $\justu\text{\rm -}\!\on{Mod}$ is exact.
Let $\functor{U}: \wmod \rightarrow \mathbf{Vec}^{\Lambda}$ be the functor sending a module in $\wmod$ to its (uniquely determined) integral weight space decomposition.

\begin{lemma}
 The functor $\functor{U}$ is strictly monoidal.
\end{lemma}

\begin{proof}
 If $M,M' \in \justu\text{\rm -}\!\on{Mod}$ and $v \in M,v' \in M'$ are weight vectors for $\lambda,\lambda' \in \Lambda$ respectively, then, since $K_{\alpha}$ is grouplike for every $\alpha \in \Phi^{\vee}$, we have that $v \otimes v'$ is a weight vector for $\lambda + \lambda'$ in $M \kotimes M'$. Since the $\lambda$-weight space $M_{\lambda}$ of $M$ is by definition the $\lambda$-homogeneous component $\functor{U}(M)_{\lambda}$ for $\functor{U}(M)$, we find
 \[
 \functor{U}(M \kotimes M')_{\lambda''} = \bigoplus_{\lambda''= \lambda + \lambda'} M_{\lambda} \kotimes M_{\lambda'} = (\functor{U}(M) \otimes \functor{U}(M'))_{\lambda''}.
 \]
\end{proof}

\begin{lemma}
 The functor $\functor{U}$ has a left adjoint $\functor{L}$, which is the extension of the assignment
 \[
 \Bbbk_{\lambda} \mapsto \dotu_{\lambda} := \justu / \sum_{\alpha \in \Phi^{\vee}} \justu (K_{\alpha} - q^{\left\langle \alpha, \lambda\right\rangle})
 \]
 to small coproducts.
\end{lemma}

\begin{proof}
 The image of every PBW monomial of $\justu$ in the quotient $\functor{L}(\Bbbk_{\lambda})$ is a weight vector for an integral weight, which suffices to conclude that $\functor{L}$ is a well-defined functor. To establish the claimed adjunction we have
 \[
 \on{Hom}_{\justu}(\dotu_{\lambda},M) \simeq \setj{v \in M \; | \; K_{\alpha}v = q^{\left\langle \alpha, \lambda\right\rangle}} = M_{\lambda} = \on{Hom}_{\mathbf{Vec}^{\Lambda}}(\Bbbk_{\lambda}, \functor{U}(M)),
 \]
  where $M_{\lambda}$ is the weight space in $M$ for $\lambda$, hence the homogeneous component of $M$ of degree $\lambda$.
\end{proof}

Given $\mu,\lambda \in \Lambda$, let ${}_{\mu}\dotu_{\lambda} := \justu / \sum_{\alpha \in \Phi^{\vee}}\big( \justu (K_{\alpha} - q^{\left\langle \alpha, \lambda\right\rangle}) + (K_{\alpha}-q^{\left\langle \alpha, \mu\right\rangle})\justu\big)$.

\begin{lemma}
 There is an isomorphism $(\dotu_{\lambda})_{\mu} \simeq {}_{\mu}\dotu_{\lambda}$.
\end{lemma}

\begin{proof}
 It suffices to compute the weight of vectors in $\dotu_{\lambda}$ given by the
 images of PBW monomials, with factors of the form $K_{\alpha}$ written rightmost.
\end{proof}

\begin{corollary}\label{dotustructure}
 The functor $\functor{T}$ defined by $\functor{T}(\Bbbk_{\lambda})_{\mu} = {}_{\mu}\dotu_{\lambda}$ is a coproduct-preserving Hopf monad on $\mathbf{Vec}^{\Lambda}$. As such, it equips the
 collection $\setj{{}_{\mu}\dotu_{\lambda}}_{\mu,\lambda}$  with idempotents $e_{\lambda} \in {}_{\lambda}\dotu_{\lambda}$ and multiplication maps
 \[
{}_{\lambda}\dotu_{\lambda'} \kotimes \; {}_{\lambda'}\dotu_{\lambda''} \rightarrow {}_{\lambda}\dotu_{\lambda''}
 \]
 yielding a locally unital algebra structure, as well as comultiplication maps
 \[
  \Delta_{\mu,\mu',\lambda,\lambda'}: {}_{\mu + \mu'}\dotu_{\lambda + \lambda'} \rightarrow {}_{\mu}\dotu_{\lambda}\kotimes \; {}_{\mu'}\dotu_{\lambda'}
 \]
 and a counit map $\dotu_{0} \rightarrow \Bbbk$, satisfying the axioms of \autoref{mainresult}.
\end{corollary}

Thus, Property~\ref{property1} stated in \cite{KL} becomes an instance of the Tannakian reconstruction for Hopf monads developed in \cite{BV}:
\begin{corollary}
 The category $\wmod$ is monoidally equivalent to the Eilenberg--Moore category of the Hopf monad $\functor{T}$ of \autoref{dotustructure}. This latter category naturally identifies with the category of locally unital modules for the locally unital algebra $\dotu$, via \autoref{mainresult}.
\end{corollary}

\begin{remark}
 To a representation theorist it may seem confusing that the reconstruction argument we use does not involve finite-dimensional representations of $\justu$, and that the forgetful functor does not take a category of finite-dimensional (or e.g. degree-wise) vector spaces as its target.

 However, the advantage of finite-dimensional spaces is merely that the existence of an exact fiber functor $\functor{U}: \cat{C} \rightarrow \mathbf{vec}$ automatically provides a right $\mathbf{Ind}$-adjoint $\functor{G}: \mathbf{Vec} \rightarrow \mathbf{Ind}(\cat{C})$. The reconstruction explained e.g. in \cite[Section~5.4]{EGNO} is then in fact an instance of the results of \cite{BV} applied to the monadic adjunction $\mathbf{Ind}(\functor{U}) \dashv \functor{G}$.
\end{remark}

\subsection{A subtle sanity check}

\autoref{dotustructure} provides the {\it kind} of structure on $\dotu$ described in \cite{Lu}, however it does not verify that it defines {\it the same} structure as \cite{Lu}. Of course, that the structures should differ seems a priori implausible, but, as exemplified for instance by \cite{WW}, when studying quantum groups, one must be wary of imps.\footnote{The author dedicates this footnote to suggest naming the counterexample of \cite{WW} ``Lusztig's imp'', in resemblance to ``Maxwell's demon''.} In the sequel, we dispel the impish possibility. Towards that, we need an additional monadic notion.

\begin{definition}\label{monadmorphism}
 Let $\functor{T}$ be a monad on a category $\cat{A}$ and $\functor{T'}$ a monad on a category $\cat{A'}$. Given a functor $\functor{Q}: \cat{A}\rightarrow \cat{A'}$, the structure of a {\it monad morphism} on $\functor{Q}$ comprises a transformation $\tau: \functor{T'}\circ \functor{Q} \Rightarrow \functor{Q}\circ \functor{T}$, such that
 $\tau_{X}\circ (\mu_{\functor{T'}})_{\functor{Q}(X)} = \functor{Q}((\mu_{T})_{X})\circ \tau_{\functor{T}(X)}\circ \functor{T'}(\tau_{X})$ and $\functor{Q}((\eta_{\functor{T}})_{X}) = \tau_{X}\circ (\eta_{\functor{T'}})_{\functor{Q}(X)}$.
\end{definition}

Recall that a morphism of $\Bbbk$-algebras $A \rightarrow B$ induces a restriction functor, and furthermore that if a functor $\functor{G}: A\text{\rm -}\!\on{Mod} \rightarrow B\text{\rm -}\!\on{Mod}$ is compatible with forgetful functors $\functor{U}^{A}: A\text{\rm -}\!\on{Mod} \rightarrow \mathbf{Vec}$ and $\functor{U}^{B}: B\text{\rm -}\!\on{Mod} \rightarrow \mathbf{Vec}$ in that $\functor{U}^{B} \circ \functor{G} = \functor{U}^{A}$, then $\functor{G}$ is the restriction along the algebra homomorphism defining the $A$-module structure on $B$. The following is an analogue of that claim:
\begin{proposition}\label{correspondence}
 Let $\functor{T}$ be a monad on a category $\cat{A}$ and $\functor{T'}$ a monad on a category $\cat{A'}$. Given a functor $\functor{Q}: \cat{A}\rightarrow \cat{A'}$, there is a one-to-one correspondence between functors $\widetilde{\functor{Q}}: \mathbf{EM}(\functor{T}) \rightarrow \mathbf{EM}(\functor{T}')$ such that $\functor{Q} \circ \functor{U}^{\functor{T}} = \functor{U}^{\functor{T}'} \circ \widetilde{\functor{Q}}$, and monad morphism structures $\tau: \functor{T}' \circ \functor{Q} \Rightarrow \functor{Q}\circ \functor{T}$ on $\functor{Q}$.

 Moreover, if $\cat{A,A'}$ are monoidal, $\functor{Q}$ is strong monoidal, and $\functor{T,T'}$ are oplax monoidal monads, then $\widetilde{\functor{Q}}$ is strong monoidal if and only if $\tau$ is an oplax monoidal transformation.
\end{proposition}

\begin{proof}
 This can be deduced directly from the $2$-categorical universal property of the Eilenberg--Moore construction, but we instead spell out the assignments in both ways and leave to the reader to verify that they are mutually inverse, as well as the second claim.

 Given a monad morphism $\tau$, the functor $\widetilde{Q}$ sends $(X,\nabla_{X}: \functor{T}(X) \rightarrow X)$ to $(\functor{Q}(X), \functor{Q}(\nabla_{X})\circ \tau_{X})$.

 Given a functor $\widetilde{\functor{Q}}$ such that $\functor{Q} \circ \functor{U}^{\functor{T}} = \functor{U}^{\functor{T}'} \circ \widetilde{\functor{Q}}$, the transformation $\tau$ is defined as the composite
 \begin{equation}\label{obtaintau}
 \begin{aligned}
  &\functor{T'}(\functor{Q}(X))\xrightarrow{\functor{T'}(\functor{Q}(\eta_{X}))} \functor{T'}(\functor{Q}(\functor{T}(X))) = (\functor{T'}\circ \functor{Q}\circ \functor{U}^{\functor{T}}\circ \functor{L}^{\functor{T}})(X)\\
  &= (\functor{T}' \circ \functor{U}^{\functor{T}'} \circ \widetilde{\functor{Q}} \circ \functor{L}^{\functor{T}})(X) = \functor{T}'(\functor{Q}(\functor{T}(X))) \xrightarrow{\nabla_{\widetilde{\functor{Q}}(\functor{L}^{\functor{T}}(X))}} \functor{Q}(\functor{T}(X)).
 \end{aligned}
 \end{equation}
 Here, it is important to remember that, as an object of $\cat{A}'$, the object $(\functor{U}^{\functor{T}'} \circ \widetilde{Q} \circ \functor{L}^{\functor{T}})(X)$ {\it equals} $\functor{Q}(\functor{T}(X))$.
\end{proof}

The following is evident:
\begin{lemma}\label{commutativesquare}
 The following is a strictly commutative diagram of strong monoidal functors:
\[\begin{tikzcd}
	\wmod && {\justu\text{\rm -}\!\on{Mod}} \\
	{\mathbf{Vec}^{\Lambda}} && {\mathbf{Vec}}
	\arrow[hook, from=1-1, to=1-3]
	\arrow["{\functor{U}}"', from=1-1, to=2-1]
	\arrow["{\on{forget}}", from=1-3, to=2-3]
	\arrow["{\on{forget}}", from=2-1, to=2-3]
\end{tikzcd}\]
\end{lemma}

\begin{corollary}
 Setting $\cat{A} = \mathbf{Vec}^{\Lambda}, \cat{A}' = \mathbf{Vec}, \functor{T} = \dotu$ and $\functor{T'} = \justu \kotimes -$, the diagram of \autoref{commutativesquare} yields an oplax monoidal monad morphism $\tau$ under \autoref{correspondence}.
 For $W \in \mathbf{Vec}^{\Lambda}$, the map $\tau_{W}$ can be written as
 \[
  \begin{aligned}
   \justu \kotimes \on{forget}(W) &\rightarrow \coprod_{\lambda \in \Lambda} \justu \kotimes \dotu_{\lambda} \kotimes W_{\lambda} \rightarrow \coprod_{\lambda} \dotu_{\lambda} \kotimes W_{\lambda} \\
   v \otimes w &\longmapsto (v \otimes e_{\lambda} \otimes w_{\lambda})_{\lambda} \longmapsto (\pi_{\lambda}(v)\otimes w_{\lambda})_{\lambda}
  \end{aligned}
 \]
 In particular, $\tau_{\Bbbk_{\lambda}}$ can be identified with the projection map $\pi_{\lambda}: \justu \rightarrow \dotu_{\lambda}$.
\end{corollary}

\begin{proof}
 Unraveling \eqref{obtaintau}, this follows from writing $\eta^{\dotu}_{W}$ as
 \[
 \begin{aligned}
  W \mapsto \coprod_{\lambda} \dotu_{\lambda}\kotimes W_{\lambda} \\
  w \mapsto (e_{\lambda} \otimes w_{\lambda})_{\lambda}
 \end{aligned}
 \]
 and the fact that the $\justu$-action on $e_{\lambda}$ is just the projection $\justu \twoheadrightarrow \dotu_{\lambda}$.
\end{proof}

Given integral weights $\lambda,\mu$, let $\pi_{\mu,\lambda}: \justu \twoheadrightarrow {}_{\mu}\dotu_{\lambda}$ be the composite projection, first onto $\dotu_{\lambda}$ and then onto its $\mu$-weight space.
\begin{proposition}\label{finalequations}
 The multiplication and comultiplication maps of \autoref{dotustructure} satisfy the equations
 \begin{equation}\label{oneweshow}
  \pi_{\sigma,\lambda}(ts) = \sum_{\mu \in \Lambda} \pi_{\sigma,\mu}(t)\pi_{\mu,\lambda}(s) \text{ for all } t,s \in \justu
 \end{equation}
 and
 \begin{equation}\label{onewehide}
 \Delta_{\lambda_{1}',\lambda_{1}'',\lambda_{2}',\lambda_{2}''}(\pi_{\lambda'_{1}+\lambda_{2}',\lambda_{1}''+\lambda_{2}''}(x)) = (\pi_{\lambda_{1}',\lambda_{1}''} \otimes \pi_{\lambda_{2}', \lambda_{2}''})(\Delta(x)), \text{ for all } x \in \justu.
 \end{equation}
 In particular, the second equation is verbatim \cite[23.1.5]{Lu}, and the first equation entails \cite[23.1.1(b)]{Lu}.
\end{proposition}

\begin{proof}

 The first axiom of \autoref{monadmorphism} amounts to the commutativity of
\[\begin{tikzcd}[ampersand replacement=\&,row sep=scriptsize]
	{\functor{T'}\circ \functor{T'}\circ\functor{Q}} \&\& {\functor{T'}\circ\functor{Q}} \\
	{\functor{T'}\circ\functor{Q}\circ\functor{T}} \& {\functor{Q}\circ\functor{T}\circ\functor{T}} \& {\functor{Q}\circ\functor{T}}
	\arrow["{\mu_{\functor{T'}}\functor{Q}}"', from=1-1, to=1-3]
	\arrow["{\functor{T'}\tau}", from=1-1, to=2-1]
	\arrow["\tau", from=1-3, to=2-3]
	\arrow["{\tau\functor{T}}", from=2-1, to=2-2]
	\arrow["{\functor{Q}\mu_{\functor{T}}}", from=2-2, to=2-3]
\end{tikzcd}\]
which, setting $\functor{Q} = \on{forget}, \functor{T}=\dotu$ and $\functor{T'} = \justu$, evaluates at the component $\Bbbk_{\lambda}$ to
\[\begin{tikzcd}[ampersand replacement=\&,column sep=small,row sep=scriptsize]
	{\justu \kotimes \justu \kotimes \Bbbk_{\lambda}} \&\& {\justu \kotimes \Bbbk_{\lambda}} \& {\dotu_{\lambda}} \\
	{\justu \kotimes \dotu_{\lambda}} \& {\coprod\limits_{\mu} \dotu_{\mu} \kotimes \; {}_{\mu}\dotu_{\lambda}} \& {\coprod\limits_{\sigma,\mu} {}_{\sigma}\dotu_{\mu} \kotimes \; {}_{\mu}\dotu_{\lambda}} \& {\coprod\limits_{\sigma} {}_{\sigma}\dotu_{\lambda} }
	\arrow["{\mu\otimes \Bbbk_{\lambda}}", from=1-1, to=1-3]
	\arrow["{\justu \otimes \tau_{\Bbbk_{\lambda}}}"', from=1-1, to=2-1]
	\arrow["\tau", from=1-3, to=1-4]
	\arrow["{=}"', from=1-4, to=2-4]
	\arrow["{\tau_{\dotu_{\lambda}}}", from=2-1, to=2-2]
	\arrow["\simeq", from=2-2, to=2-3]
	\arrow["\mu", from=2-3, to=2-4]
\end{tikzcd}\]
Evaluating $t \otimes s \otimes 1$ along the two paths yields precisely \autoref{oneweshow}.
Similarly, the oplax monoidal axiom for $\tau$ can be expressed as the commutativity of
\[\begin{tikzcd}[ampersand replacement=\&,row sep=scriptsize]
	{\functor{T'}\functor{Q}(X \otimes Y)} \& {\functor{Q}\functor{T}(X \otimes Y)} \& {\functor{Q}(\functor{T}(X) \otimes \functor{T}(Y))} \\
	{\functor{T}'(\functor{Q}(X)\otimes \functor{Q}(Y))} \& {\functor{T'}\functor{Q}(X)\otimes \functor{T'}\functor{Q}(Y)} \& {\functor{Q}\functor{T}(X)\otimes \functor{Q}\functor{T}(Y)}
	\arrow["{\tau_{X \otimes Y}}", from=1-1, to=1-2]
	\arrow["\simeq"', from=1-1, to=2-1]
	\arrow["{\functor{Q}(\Delta^{\functor{T}}_{X,Y})}", from=1-2, to=1-3]
	\arrow["\simeq", from=1-3, to=2-3]
	\arrow["{\Delta^{\functor{T'}}_{\functor{Q}(X),\functor{Q}(Y)}}", from=2-1, to=2-2]
	\arrow["{\tau_{X}\otimes \tau_{Y}}", from=2-2, to=2-3]
\end{tikzcd}\]
which can be evaluated to
\[\begin{tikzcd}[ampersand replacement=\&,row sep=scriptsize]
	{\justu \kotimes \Bbbk_{\lambda + \mu}} \& {\dotu_{\lambda + \mu}} \& {\coprod {}_{\lambda'}\dotu_{\lambda} \kotimes \; {}_{\mu'}\dotu_{\mu}} \\
	\justu \& {\justu \kotimes \justu} \& {\dotu_{\lambda}\kotimes \dotu_{\mu}}
	\arrow["\tau", from=1-1, to=1-2]
	\arrow["\simeq"', from=1-1, to=2-1]
	\arrow["{(\Delta_{\lambda',\lambda,\mu',\mu})_{\lambda',\mu'}}", from=1-2, to=1-3]
	\arrow["\simeq", from=1-3, to=2-3]
	\arrow["\Delta", from=2-1, to=2-2]
	\arrow["{\tau_{\Bbbk_{\lambda}}\otimes \tau_{\Bbbk_{\mu}}}", from=2-2, to=2-3]
\end{tikzcd}\]
and \eqref{onewehide} follows by evaluating at $x \otimes 1$.
\end{proof}

Since the Hopf algebra structure on $\justu$ and the equations of \autoref{finalequations} clearly determine uniquely the maps \autoref{dotustructure}, and both these maps and the maps of \cite{Lu} satisfy said equations, we find:

\begin{corollary}\label{samemaps}
 The maps of \autoref{dotustructure} obtained via Tannakian reconstruction of a Hopf monad from the fiber functor $\wmod \rightarrow \mathbf{Vec}^{\Lambda}$, coincide with those introduced in \cite[23.1.1(b)]{Lu} and \cite[23.1.5]{Lu}.
\end{corollary}

\subsection{Braiding}

We conclude with a short remark regarding the $R$-matrix defined in \cite[Chapter~4]{Lu}. There is a notion of an $R$-matrix for a Hopf monad, see \cite[Section~8.2]{BV}. Such an $R$-matrix is specified by a collection of maps $X \otimes Y \rightarrow \functor{T}(Y) \otimes \functor{T}(X)$, for all $X,Y$, obeying a number of axioms; in our case, we can again reduce to $X = \Bbbk_{\lambda}$ and $Y = \Bbbk_{\mu}$, and see that a Hopf monadic $R$-matrix for $\dotu$ would be specified by a collection of graded maps $\Bbbk_{\lambda + \mu} \rightarrow \dotu_{\mu} \kotimes \dotu_{\lambda}$, for all $\lambda, \mu \in \Lambda$. Hence it would specify a collection of elements $\Theta(e_{\lambda} \otimes e_{\mu}) \in \bigoplus_{\sigma + \tau = \lambda + \mu} \dotu_{\lambda} \kotimes \dotu_{\mu}$. However, it is easy to verify that the elements of similar form obtained from the construction of \cite[Chapter~4]{Lu} are infinite sums, e.g. for $\mathfrak{g} = \mathfrak{sl}_{2}$, it will be a sum of the form $\sum_{n=0}^{\infty} c_{n} \big(F^{n}e_{\lambda} \otimes E^{n}e_{\mu}\big)$, where $c_{n}$ are non-zero coefficients for all $n$. Indeed, the modules $\dotu_{\lambda}$ are not integrable for any $\lambda$.

The fact that this convergence problem persists was to be expected: by \cite[Theorem~8.5]{BV}, $R$-matrices for a Hopf monad and braided structures on its Eilenberg--Moore category are in bijection, so if the issue of convergence of this sum was to somehow resolve itself merely by taking the point of view of monads over $\mathbf{Vec}^{\Lambda}$, then \cite[Chapter~4]{Lu} would construct a genuine braiding on $\wmod$ which wouldn't reference a completed tensor product. This is of course not the case, and is often remedied by instead working with the $\hbar$-adic approach (i.e. working over $\mathbb{C}[[\hbar]]$) or with the unrolled quantum group.

Beyond these
it seems possible to describe the $R$-matrix of \cite[Chapter~4]{Lu} as a {\it small braiding} as in \cite{FRS}, by considering tensor products of finite-dimensional (or integrable) $\justu$-modules with modules in $\wmod$. Alternatively, one could perhaps view $\dotu$ as an oplax monoidal monad on the {\it (left) skew-monoidal} (in the sense of \cite{Sz}) structure on $\mathbf{Vec}^{\Lambda}$ given by $(V \boxtimes W)_{\lambda} = \prod_{\lambda = \lambda' + \lambda''} V_{\lambda'} \kotimes W_{\lambda''}$. This would result in a non-standard skew-monoidal structure on $\wmod$, for which however $\wmod$ could be braided in the more naive sense of the word.



\begin{thebibliography}{99999999999}
\bibitem[BHLW]{BHLW} A.~Beliakova, K.~Habiro, A.D.~Lauda, B.~Webster. Current algebras and categorified quantum groups, J. Lond. Math. Soc. (2), 95(2017), no. 1, 248–276.
\bibitem[BZBJ]{BZBJ} David Ben-Zvi, Adrien Brochier, and David Jordan. Integrating quantum groups over surfaces. J. Topol. 11.4 (2018), pp. 874–917. issn: 1753-8416. doi: 10.1112/topo.12072.
\bibitem[BV]{BV} A.~Brugui{\' e}res, A.~Virelizier. Hopf monads. Adv. Math., {\bf 215}(2):679–733, 2007.
\bibitem[CKW]{CKW} A.~Carboni, S.~Kasangian, R.~Walters. An axiomatics for bicategories of modules. J. Pure Appl. Algebra, 45(2):127–141, 1987
\bibitem[EQ]{EQ} B.~Elias, Y.~Qi. An approach to categorification of some small quantum groups II. Adv. Math., 288:81–151, 2016.
\bibitem[EGNO]{EGNO} P.~Etingof, S.~Gelaki, D.~Nikshych, V.~Ostrik. Tensor categories. Mathematical Surveys and Monographs {\bf 205}. American Mathematical Society, Providence, RI, 2015.
\bibitem[EO]{EO} P.~Etingof, V.~Ostrik. Module categories over representations of $\on{SL}_{q}(2)$ and graphs. Math. Res. Lett. {\bf 11} (2004)
\bibitem[FRS]{FRS} T.~Franke, I.~Runkel, V.~Schomerus. Braided module categories from small braidings.
\bibitem[HK]{HK} J. Hong and S.-J. Kang, Introduction to Quantum Groups and Crystal Bases, Graduate Studies in Mathematics, vol. 42. Providence, RI, USA: American Mathematical Society, 2002.
\bibitem[Ke]{Ke} G.~M.~Kelly. Doctrinal adjunction. Category Sem., Proc., Sydney 1972/1973, Lect. Notes Math. 420, 257-280 (1974). 1974.
\bibitem[KL]{KL} M.~Khovanov, A.~Lauda, A categorification of quantum $\mathfrak{sl}(n)$, Quantum Topology {\bf 1} (2010), 1–92.
\bibitem[Lu]{Lu} G.~Lusztig. Introduction to quantum groups, volume 110 of Progress in Mathematics.
Birkh{\" a}user Boston Inc., Boston, MA, 1993.
\bibitem[McC]{McC} P.~McCrudden. Opmonoidal monads. Theory and Applications of Categories, vol. 10, no. 19, pp. 469–485, 2002, doi: 10.70930/tac/q0vnzn7c.
\bibitem[Mo]{Mo} I.~Moerdijk. Monads on tensor categories. Journal of Pure and Applied Algebra, vol. 168, nos. 2–3, pp. 189–208, Mar. 2002, doi: 10.1016/S0022-4049(01)00096-2.
\bibitem[Po]{Po} L.~Positselski, Homological Algebra of Semimodules and Semicontramodules: Semi-infinite Homological Algebra of Associative Algebraic Structures. Basel, Switzerland: Birkhäuser, 2010, Monografie Matematyczne, vol. 70.
\bibitem[SV]{SV} L.~Schelstraete, P.~Vaz. Odd Khovanov homology and higher representation theory. arXiv: 2311.14394
\bibitem[St]{St} M.~H.~Stone. The theory of representations for Boolean algebras. Transactions of the American Mathematical Society, vol. 40, no. 1, pp. 37–111, Jul. 1936, doi: 10.2307/1989664.
\bibitem[Sz]{Sz} K.~Szlachányi. Skew-monoidal categories and bialgebroids. Adv. Math., vol. 231, no. 3–4, pp. 1694–1730, 2012, doi: 10.1016/j.aim.2012.06.027.
\bibitem[WW]{WW} L.~Wang, Z.~Wojciechowski. No braiding for quantum $\on{sl}2$ reps -- a short proof. arXiv: 2610.29748
\end{thebibliography}
\end{document}